\documentclass[11pt,a4paper]{amsart}
\usepackage[utf8]{inputenc}
\usepackage[T1]{fontenc}
\usepackage{lmodern}
\usepackage{amsmath,amssymb,amsthm,mathtools}
\usepackage{mathrsfs}
\usepackage[margin=2.7cm]{geometry}
\usepackage{microtype}
\usepackage{enumitem,booktabs,graphicx,float}
\usepackage[hidelinks]{hyperref}
\hypersetup{pdftitle={Point-source control of acoustic waves on the Bethe lattice: reachable sets and sharp control costs},pdfauthor={Kais Ammari and Mourad Sini},pdfsubject={Reachability, minimum-norm reconstruction and spectral control costs},pdfkeywords={wave equation, Bethe lattice, point sources, control, Toeplitz matrices}}
\allowdisplaybreaks[2]
\newtheorem{theorem}{Theorem}[section]
\newtheorem{proposition}[theorem]{Proposition}
\newtheorem{lemma}[theorem]{Lemma}
\newtheorem{corollary}[theorem]{Corollary}
\theoremstyle{definition}

\newtheorem{remark}[theorem]{Remark}
\numberwithin{equation}{section}
\newcommand{\R}{\mathbb R}
\newcommand{\C}{\mathbb C}
\newcommand{\Z}{\mathbb Z}
\newcommand{\T}{\mathbb T}
\newcommand{\B}{\mathfrak B}
\newcommand{\Ar}{\vec{\mathcal A}}
\newcommand{\Hh}{\mathcal H}
\newcommand{\X}{\mathcal X}
\newcommand{\U}{\mathbb U}
\newcommand{\Gr}{\mathbf C}
\newcommand{\cs}{c_*}
\newcommand{\Sig}{\Sigma_*}
\newcommand{\dd}{\,\mathrm d}
\newcommand{\ip}[2]{\langle #1,#2\rangle}
\newcommand{\norm}[1]{\lVert #1\rVert}
\newcommand{\Ran}{\operatorname{Ran}}

\newcommand{\dist}{\operatorname{dist}}

\DeclareMathOperator{\spanop}{span}
\DeclareMathOperator{\arcosh}{arcosh}

\title[Point-source control on the Bethe lattice]{Point-source control of waves on the Bethe lattice:\\ reachable sets and sharp control costs}
\author{Ka\"is Ammari}
\address{LR Analysis and Control of PDEs, LR22ES03, Department of Mathematics, Faculty of Sciences of Monastir, University of Monastir, Tunisia}
\email{kais.ammari@fsm.rnu.tn}
\author{Mourad Sini}
\address{RICAM, Austrian Academy of Sciences, Altenbergerstrasse 69, 4040 Linz, Austria}
\email{mourad.sini@oeaw.ac.at}
\date{}

\begin{document}
\begin{abstract}
\noindent Let $\B$ be the infinite degree-three metric tree with unit edge lengths. We consider the Kirchhoff wave equation $k^{-1}w_{tt}-\rho^{-1}w_{xx}=\sum_{j=1}^M q_j(t)\delta_{z_j}$, with zero initial data, distinct edge-midpoint sources $z_j$, and amplitudes $q\in L^2(0,T)^M$. For every finite $T>0$, we characterize the terminal reachable set as a proper closed subspace of the homogeneous energy space. A travelling-profile representation identifies its fibres with finite Krylov spaces of the unitary Kirchhoff propagator. If $\Gr_N$ is the corresponding block Toeplitz Gram matrix, $c=\sqrt{k/\rho}$, $Z=\sqrt{k\rho}$ and $N=\lceil cT\rceil$, the optimal energy bounds are
\[
Z\lambda_{\min}(\Gr_N)\norm q_2^2
\le E_w(T)\le Z\lambda_{\max}(\Gr_N)\norm q_2^2.
\]
The fibre pseudoinverses give the unique minimum-norm control and a coercive estimate on the orthogonal complement of the control kernel. For several actuators, the polynomial relation module of their propagator orbits has a reduced basis of degrees $\nu_i\ge2$, and $\dim\ker\Gr_N=\sum_i(N-\nu_i)_+$. If this module is nonzero, injectivity holds precisely for $cT\le\min_i\nu_i$; an explicit nine-source configuration realizes the threshold $cT=2$. For one actuator, the terminal map is injective for every finite time. Its spectral measure gives an exact Fourier-domain energy identity, with an absolutely continuous part supported on $|\cos\theta|\le2\sqrt2/3$ and an atom of mass $1/6$ at $\theta=\pi$. We prove the sharp estimates
\[
\lambda_{\min}(\Gr_N)\asymp\sqrt N\,2^{-N/2},
\qquad
\lambda_{\max}(\Gr_N)=\frac N6+O(N^{-1}).
\]
Thus the spectral gaps determine the exponential and algebraic scales of the worst-case reconstruction cost, while the trapped component determines the leading energy gain.
\end{abstract}
\maketitle

\section{Introduction}\label{sec:introduction}

\subsection{Mathematical setting}
\noindent Let $\B$ denote the infinite metric tree in which every vertex has degree three and every edge has length one. We use the term Bethe lattice for this graph; it is also called the $2$-regular Bethe lattice when the branching number, rather than the vertex degree, is used. Let $\mathcal V$ and $\mathcal A$ be its vertex and unoriented edge sets. Fix distinct edges $A_1,\ldots,A_M$, and write $z_j=m(A_j)$ for their midpoints. For constants $k,\rho>0$, consider
\begin{equation}\label{eq:physical}
\begin{cases}
k^{-1}w_{tt}-\rho^{-1}w_{xx}=\displaystyle\sum_{j=1}^M q_j(t)\delta_{z_j},
       & (t,x)\in(0,T)\times(\B\setminus\mathcal V),\\
w \text{ is continuous at each vertex},\quad
\displaystyle\sum_{e\ni v}\partial_{\nu_e}w(t,v)=0,
       & v\in\mathcal V,\\
w(0)=w_t(0)=0.
\end{cases}
\end{equation}
Here $\partial_{\nu_e}$ points from the vertex into the edge. The controls belong to $L^2(0,T)^M$ and are extended by zero outside $(0,T)$. The sound speed, impedance and energy are
\begin{equation}\label{eq:physical-energy}
c=\sqrt{k/\rho},\qquad Z=\sqrt{k\rho}=\rho c,\qquad
E_w(t)=\frac12\sum_{e\in\mathcal A}\int_e
 \bigl(k^{-1}|w_t|^2+\rho^{-1}|w_x|^2\bigr)\dd x.
\end{equation}
We work in the full homogeneous energy space
\[
\begin{aligned}
\mathcal E_{k,\rho}&=\mathcal D(\B)\times L^2(\B),\\
\mathcal D(\B)&=
\{f\in H^1_{\mathrm{loc}}(\B):f\text{ is continuous at vertices},\ f'\in L^2(\B)\}/\C,
\end{aligned}
\]
with squared norm $\frac12(\rho^{-1}\norm{f'}_2^2+k^{-1}\norm g_2^2)$. In particular, $\mathcal D(\B)$ consists of all finite-gradient functions modulo constants. Define the terminal map by
\[
S_T:L^2(0,T)^M\longrightarrow\mathcal E_{k,\rho},
\qquad S_Tq=(w(T),w_t(T)).
\]
We seek a characterization of $\Ran S_T$, a reconstruction of the controls producing a prescribed reachable state, and sharp bounds relating the control norm to the terminal energy.

\noindent Finite propagation confines the terminal energy generated by finitely many sources to a bounded neighbourhood of the actuators. Hence exact controllability of the whole energy space is impossible at any finite time. The relevant questions concern the structure and closedness of the reachable subspace, uniqueness of the source amplitudes, and stability of their reconstruction. On the present equilateral tree, all midpoint-to-midpoint travel times are integer multiples of $1/c$. This common delay structure allows the control map to be decomposed into finite-dimensional operators, although the ambient graph is infinite.

\subsection{Main result}
\noindent We state the result in normalized units $k=\rho=c=1$, and write $\mathcal E=\mathcal E_{1,1}$. Physical units are restored below. Let $\Ar$ be the oriented edge set, $\Hh=\ell^2(\Ar)$, $I=[-1/2,1/2)$ and $\X=L^2(I;\Hh)$. On each oriented edge, $y$ denotes signed arclength from its midpoint. The travelling-profile map
\[
(\mathcal J(f,g))_{\vec e}(y)=\tfrac12\bigl(g_{\vec e}(y)-f'_{\vec e}(y)\bigr)
\]
is an isometric isomorphism from $\mathcal E$ onto $\X$. Set $\Phi_T=\mathcal J S_T$ and $\mathcal R_T=\Ran\Phi_T$, so that $\Ran S_T=\mathcal J^{-1}\mathcal R_T$ and $E_w(T)=\norm{\Phi_Tq}_{\X}^2$.

\noindent Write $a\sim b$ if $\{a,b\}\in\mathcal A$, and denote by $\delta_{(a,b)}$ the canonical basis vector of $\Hh$ for the oriented edge $(a,b)$. For a midpoint $z=m(A)$ and either orientation $\vec A$ of $A$, define
\begin{equation}\label{eq:intro-propagator}
\U\delta_{(a,b)}=-\tfrac13\delta_{(b,a)}
 +\tfrac23\sum_{\substack{d\sim b\\d\ne a}}\delta_{(b,d)},
\qquad
\xi(z)=\tfrac12(\delta_{\vec A}+\delta_{-\vec A})\in\Hh.
\end{equation}
The one-step Kirchhoff propagator $\U$ sends an incoming profile on $(a,b)$ into the reflected edge $(b,a)$ ($-1/3$) and the two other outgoing edges ($2/3$ each). The linear and continuous extension $\U$ is unitary (Section~\ref{sec:setting}), and for $F\in\Hh$ its action is
$(\U F)(a,b)=\frac23\sum_{d\sim a}F(d,a)-F(b,a)$.
Thus $\U^r$ propagates profiles for $r$ unit-time steps ($r\ge0$). The vector $\xi(z_j)$ represents the two profiles emitted at $z_j$ by a unit source and is independent of orientation.

\noindent For $y\in I$, define
\begin{align*}
\mathbb K_T(y)&=\{r\in\Z:0<r+y<T\},\qquad n_T(y)=\#\mathbb K_T(y),\\
L_y a&=\sum_{j=1}^M\sum_{r\in\mathbb K_T(y)}a_{j,r}\U^r \xi(z_j),
\qquad \mathcal K_T(y)=\Ran L_y.
\end{align*}
The indices in $\mathbb K_T(y)$ are consecutive; after reindexing them from zero, the Gram matrix of $L_y$ is $\Gr_{n_T(y)}$, where
\begin{equation}\label{eq:intro-gram}
\Gr_n=\bigl(\ip{\U^r \xi(z_j)}{\U^s \xi(z_l)}\bigr)_{(j,r),(l,s)},
\qquad 1\le j,l\le M,\quad0\le r,s<n.
\end{equation}
These matrices are block Toeplitz. We write $\dagger$ for the Moore--Penrose inverse, $\lambda_{\min}^{+}$ for the smallest strictly positive eigenvalue, and
\[
\mathscr N_T=\{\lfloor T\rfloor,\lceil T\rceil\}\setminus\{0\},
\qquad
\gamma_T=\min_{n\in\mathscr N_T}\lambda_{\min}^{+}(\Gr_n).
\]
The set $\mathscr N_T$ consists exactly of the positive fibre sizes occurring on sets of positive measure.

\begin{theorem}[Reachability, reconstruction and sharp control costs]\label{thm:main}
\noindent Let $A_1,\ldots,A_M$ be distinct actuator edges, $T>0$ and $N=\lceil T\rceil$. The following statements hold.
\begin{enumerate}[label=(\roman*),leftmargin=*]
\item \textbf{Reachable states.} The terminal map is bounded and has the proper closed range
\begin{equation}\label{eq:main-range}
\mathcal R_T
=\{p\in\X:p(y)\in\mathcal K_T(y)\text{ for almost every }y\in I\}.
\end{equation}
Its action is given by
\[
(\Phi_Tq)(y)=\sum_{j=1}^M\sum_{r\in\mathbb K_T(y)}
q_j(T-r-y)\U^r \xi(z_j).
\]

\item \textbf{Optimal bounds and minimum-norm control.} The optimal constants in
\[
c_T\norm q_2^2\le\norm{\Phi_Tq}_{\X}^2\le C_T\norm q_2^2
\]
are $c_T=\lambda_{\min}(\Gr_N)$ and $C_T=\lambda_{\max}(\Gr_N)$. Moreover, $\gamma_T>0$ and
\begin{equation}\label{eq:main-quotient}
\gamma_T\dist(q,\ker\Phi_T)^2
\le\norm{\Phi_Tq}_{\X}^2
\le C_T\dist(q,\ker\Phi_T)^2.
\end{equation}
Every $p\in\mathcal R_T$ therefore has a unique minimum-norm control $q^\dagger\in(\ker\Phi_T)^\perp$. It satisfies $\norm{q^\dagger}_2^2\le\gamma_T^{-1}\norm p_{\X}^2$ and is reconstructed, in the above fibre coordinates, by
\[
\bigl(q_j^\dagger(T-r-y)\bigr)_{j,r}
=\Gr_{n_T(y)}^\dagger L_y^*p(y).
\]
On a zero-dimensional fibre the coefficient vector is taken to be zero. For arbitrary $p\in\X$, the nearest reachable state has profile $L_y\Gr_{n_T(y)}^\dagger L_y^*p(y)$.

\item \textbf{Uniqueness and polynomial relations.} Define
\[
\mathscr M_{\mathcal A}
=\left\{P\in\C[z]^M:\sum_{j=1}^M P_j(\U)\xi(z_j)=0\right\}.
\]
If this module is zero, $\Phi_T$ is injective for every finite $T$. Otherwise it has a reduced polynomial basis of degrees $2\le\nu_1\le\cdots\le\nu_r$, with $1\le r\le M$, and
\begin{equation}\label{eq:main-nullity}
\dim\ker\Gr_n=\sum_{i=1}^r(n-\nu_i)_+,\qquad n\ge1,
\end{equation}
where $(s)_+=\max\{s,0\}$. Here ``reduced'' means that the leading coefficient vectors of the basis are linearly independent. In this case, $\Phi_T$ is injective for $T\le\nu_1$ and has an infinite-dimensional kernel for every $T>\nu_1$. Every finite configuration is thus injective for $T\le2$. The nine edges consisting of the three edges incident to one vertex and the six edges in the next shell realize the threshold $\nu_1=2$.

\item \textbf{Single-source energy identity.} For $M=1$, $\Phi_T$ is injective for every finite $T$. Put
\[
\cs=\frac{2\sqrt2}{3},\qquad
\Sig=\{\theta\in\R/(2\pi\Z):|\cos\theta|\le\cs\},\qquad
v(\theta)=\frac{\sqrt{\cs^2-\cos^2\theta}}{|\sin\theta|}
\quad(\theta\in\Sig),
\]
and extend $v\boldsymbol1_{\Sig}$ by zero off the bands and periodically to $\R$. For $q$ extended by zero and $\widehat q(\omega)=\int_{\R}q(t)e^{-i\omega t}\dd t$,
\begin{equation}\label{eq:main-energy}
\norm{\Phi_Tq}_{\X}^2
=\frac1{4\pi}\int_{\R}v(\omega)\boldsymbol1_{\Sig}(\omega)
 |\widehat q(\omega)|^2\dd\omega
 +\frac16\sum_{m\in\Z}|\widehat q((2m+1)\pi)|^2.
\end{equation}
The two terms are the energies of the propagating and trapped spectral components, respectively.

\item \textbf{Sharp single-source costs.} For $M=1$, there are constants $a,b>0$, independent of $N$, such that
\begin{equation}\label{eq:intro-sharp}
\begin{aligned}
a\sqrt N\,2^{-N/2}&\le\lambda_{\min}(\Gr_N)
\le b\sqrt N\,2^{-N/2},\\
\lambda_{\max}(\Gr_N)&=\frac N6+O(N^{-1}).
\end{aligned}
\end{equation}
Consequently,
\[
\sup_{\substack{p\in\mathcal R_T\\\norm p_{\X}=1}}
\norm{\Phi_T^{-1}p}_2^2
=\lambda_{\min}(\Gr_N)^{-1}
\asymp N^{-1/2}2^{N/2}.
\]
\end{enumerate}
\end{theorem}

\noindent Parts~(i)--(ii) are proved in Theorem~\ref{thm:reach} and Corollary~\ref{cor:reconstruction}; part~(iii) follows from Proposition~\ref{prop:short-time} and Theorems~\ref{thm:dependence} and~\ref{thm:module}. Parts~(iv)--(v) are established in Theorems~\ref{thm:energy} and~\ref{thm:sharp}. The same finite Gram matrices also yield the observation inequality \eqref{eq:observability} and the regularized reconstruction estimates of Theorem~\ref{thm:tikhonov}. Corollary~\ref{cor:many-relations} constructs arbitrarily many independent local families of null controls.

\noindent For general $k,\rho>0$, the change of variables $W(s,x)=w(s/c,x)$ and $Q(s)=\rho q(s/c)$ reduces \eqref{eq:physical} to the normalized problem at time $cT$. With $N=\lceil cT\rceil$, the optimal physical energy bounds are therefore
\begin{equation}\label{eq:intro-bounds}
Z\lambda_{\min}(\Gr_N)\norm q_{L^2(0,T)^M}^2
\le E_w(T)\le
Z\lambda_{\max}(\Gr_N)\norm q_{L^2(0,T)^M}^2,
\end{equation}
and the threshold in part~(iii) becomes $cT=\nu_1$. A vanishing lower bound in \eqref{eq:intro-bounds} records nonuniqueness, while the positive eigenvalues in \eqref{eq:main-quotient} still give stable minimum-norm reconstruction. The cost in part~(v) is a worst-case cost over the time-dependent reachable unit sphere; it does not assert increasing cost for each fixed reachable target as the available time grows.

\subsection{Relation to earlier work and originality}

\noindent Pointwise control of one-dimensional waves belongs to the classical exact-controllability and duality framework developed by Lions \cite{Lions88}. Fabre and Puel \cite{FabrePuel} study pointwise controllability as a limit of internal controllability, while Hansen and Zuazua \cite{HansenZuazua} analyze boundary controllability and stabilization for a vibrating string with an interior point mass. These works provide the bounded-domain background for singular actuation and its dependence on the state space and the physical coupling mechanism.

\noindent Singular internal stabilization of the wave equation is studied by Jaffard, Tucsnak and Zuazua \cite{JaffardTucsnakZuazua}. Ammari, Henrot and Tucsnak \cite{AmmariHenrotTucsnak} investigate pointwise stabilization of a string and the optimal location of the actuator; collocated feedback for elastic systems is treated systematically by Ammari and Nicaise \cite{AmmariNicaise}. Optimal placement of distributed controllers for the one-dimensional wave equation is considered by Privat, Tr\'elat and Zuazua \cite{PrivatTrelatZuazua13}. These related questions of stabilization and actuator design complement the finite-time reachable-state problem considered here.

\noindent The control of wave equations on finite networks has a substantial literature; see the monograph of D\'ager and Zuazua \cite{DZ}. For finite metric trees, Avdonin and Zhao \cite{AZ} establish exact controllability using Dirichlet controls at all or all but one of the boundary vertices and determine the corresponding control time. Avdonin and Edward \cite{AE} treat general finite metric graphs with suitable vertex and edge controls. These results address control of the full state on a finite network. Here the graph is infinite, the actuators are fixed internal point sources, and finite propagation makes the terminal range proper. The contribution of parts~(i)--(ii) is an exact description of that range and its inverse through finitely many Gram matrices for each fixed horizon, including configurations for which source amplitudes are not unique. Related questions of dispersion and high-frequency propagation for the Schr\"odinger equation on star-shaped networks are addressed by Ali Mehmeti, Ammari and Nicaise \cite{AMN}.

\noindent For the operator theory of metric graphs, we refer to Berkolaiko and Kuchment \cite{BK}; the spectral theory of homogeneous and regular metric trees is developed, in particular, by Carlson \cite{Carlson} and Solomyak \cite{Solomyak}. Ammari and Lebeau \cite{AL} study wave propagation on the present Bethe lattice, including the radial propagator and its spectral decomposition. We use this propagation structure to analyze the terminal control operator. The explicit actuator measure fixes the normalization of the energy identity \eqref{eq:main-energy}, and the estimates \eqref{eq:intro-sharp} identify both the exponential rate and the algebraic scale of the loss of coercivity. The atom determines the leading gain $N/6$, whereas polynomial concentration in the spectral gaps determines the scale $\sqrt N\,2^{-N/2}$. This separation connects the known spectral structure to quantitative reconstruction costs.

\noindent The comparison with point-source control in Euclidean space is particularly instructive. In three dimensions, Ammari and Sini \cite{AS3D} characterize the reachable terminal states by radiation fields. For distinct fixed sources and every fixed finite time, their terminal map from $H_0^1(0,T)^M$, equipped with the derivative norm, into $\dot H^1(\R^3)\times L^2(\R^3)$ is injective and has closed range. The endpoint conditions on the source amplitudes are essential to finite terminal energy. Their characterization gives stable reconstruction of the unique control and the best approximation of an arbitrary energy target by a reachable state. In the present metric-tree problem the natural amplitudes lie in $L^2(0,T)^M$, and closed range coexists with nonuniqueness for some actuator configurations. The common feature is an explicit terminal-state characterization adapted to the propagation geometry; the control spaces and uniqueness mechanisms are different.

\noindent For the whole-line wave equation, Ammari and Sini \cite{AS1D} describe reachable states through outgoing Riemann invariants and reduce the multi-source problem to translations on a circle. With two sources the terminal map is injective with closed range at every finite time. For ordered source locations $z_1<\cdots<z_M$ on the line, with $M\ge3$ and $T\ge2(z_M-z_1)/c$, closedness is equivalent to the rationality of all normalized interior source positions $(z_j-z_1)/(z_M-z_1)$, $2\le j\le M-1$. If one of these ratios is irrational, the range is dense and nonclosed in the compatible outgoing-state space, and small divisors govern the reconstruction cost. The time restriction is essential to that classification. On the equilateral Bethe lattice, the common travel-time lattice instead produces only finitely many fibre Gram matrices at each finite horizon, which guarantees closed range for every configuration. Branching introduces a separate obstruction: polynomial relations among the actuator orbits can destroy uniqueness without destroying closedness. The nine-source relation makes this mechanism explicit.

\noindent Point sources also arise as effective actuators generated by resonant microstructures. Mukherjee and Sini \cite{MukherjeeSini} study their realization by clusters of subwavelength bubbles and the resulting control problem on finite spectral bands. The companion bubble-control manuscript of Ammari and Sini \cite{AS-bubbles} considers sources placed inside small Minnaert bubbles, whose resonant response filters the emitted signal. Together with the free-space and whole-line problems \cite{AS3D,AS1D}, this provides a comparison of how the propagation medium and the source mechanism enter the terminal energy identity. On the Bethe lattice, the bands and the trapped component arise from the branching geometry; in the bubble problem, the frequency weighting is supplied by the resonator response. We return to this comparison after \eqref{eq:energy-identity}.

\noindent The polynomial-module formulation in part~(iii) should also be distinguished from the underlying algebraic tools. Reduced polynomial bases and their degree invariants are classical in linear systems theory; see Forney \cite{Forney}. Here they are applied to the concrete relations $\sum_jP_j(\U)\xi(z_j)=0$ of the Kirchhoff propagator. The resulting nullity formula and the correspondence between the least relation degree and the threshold for loss of injectivity describe the temporal control kernels of this model. They constitute an algebraic characterization, not a geometric classification of every actuator configuration or a universal finite stopping criterion for deciding injectivity at all times. Likewise, the regularization in Theorem~\ref{thm:tikhonov} is an application of classical Tikhonov theory \cite{EHN}: its role is to give an explicit fibre formula and quantitative noise and bias estimates in terms of the positive Gram eigenvalues.

\noindent Taken together, the results identify three distinct features of point-source control on this infinite tree: closed range follows from commensurate propagation delays, nonuniqueness is encoded by polynomial orbit relations, and the sharp single-source cost reflects the gaps and the trapped component of the actuator spectrum. Theorems~\ref{thm:main} and~\ref{thm:module} keep these issues separate while expressing them through the same finite Gram matrices.

\subsection*{Organisation}
\noindent Section~\ref{sec:setting} specifies the energy space and the propagator. Section~\ref{sec:reach} proves the closed-range theorem and derives reconstruction, observation and regularization formulas. Section~\ref{sec:multiple} studies uniqueness, polynomial relations and configurations with multiple local families of null controls. Section~\ref{sec:spectral} computes the actuator spectral measure and derives the energy identity. Section~\ref{sec:cost} proves the sharp estimates \eqref{eq:intro-sharp}, and Section~\ref{sec:outlook} records further questions. Reproducible numerical checks are provided in Appendix~\ref{app:numerics}.

\section{Energy space and propagation}\label{sec:setting}

\subsection{The homogeneous energy space}
\noindent Let
\[
\mathcal D(\B)=
\{f\in H^1_{\mathrm{loc}}(\B): f\text{ is continuous at the vertices},\ f'\in L^2(\B)\}/\C.
\]
Here local Sobolev regularity is understood edgewise, with continuity across vertices. The norm of a class is $\norm{f'}_{L^2(\B)}$. This is the full finite-Dirichlet-energy space modulo constants, not the closure of compactly supported functions. The normalized state space is
\[
\mathcal E=\mathcal D(\B)\times L^2(\B),\qquad
\norm{(f,g)}_{\mathcal E}^2=\frac12\bigl(\norm{f'}_2^2+\norm g_2^2\bigr).
\]
The distinction between these homogeneous-space conventions matters on an infinite tree; the one above is the space used throughout.

\noindent Let $\Ar$ be the set of oriented edges, $\Hh=\ell^2(\Ar)$, and $I=[-1/2,1/2)$. Each oriented edge is parametrized by signed arclength $y$ from its midpoint. Reversing the orientation replaces $y$ by $-y$. Set
\[
\X=L^2(I;\Hh),\qquad
(\mathcal J(f,g))_{\vec e}(y)=\frac12\bigl(g_{\vec e}(y)-f'_{\vec e}(y)\bigr).
\]
We use complex Hilbert spaces, with inner products conjugate-linear in the first argument. All results restrict to real controls and states.

\begin{lemma}\label{lem:profile-space}
\noindent The map $\mathcal J:\mathcal E\to\X$ is an isometric isomorphism. In particular, for the travelling profile $p=\mathcal J(u,u_t)$,
\begin{equation}\label{eq:energy-profile}
E_u(t)=\int_I\norm{p(t,y)}_{\Hh}^2\dd y.
\end{equation}
\end{lemma}
\begin{proof}
\noindent For one chosen orientation of an edge, the inverse identities are
\[
g_{\vec e}(y)=p_{\vec e}(y)+p_{-\vec e}(-y),\qquad
f'_{\vec e}(y)=p_{-\vec e}(-y)-p_{\vec e}(y).
\]
They give the norm identity after integration. Conversely, these formulas produce $g,f'\in L^2(\B)$ from any $p\in\X$. Integrating $f'$ along the unique finite path from a fixed root constructs a continuous $H^1_{\mathrm{loc}}$ function, unique modulo constants. There is no cycle compatibility condition on a tree. This also proves completeness of the stated homogeneous space.
\end{proof}

\subsection{The one-step propagator}
\noindent At a degree-three Kirchhoff vertex, an incoming travelling profile is reflected with coefficient $-1/3$ and transmitted into each other edge with coefficient $2/3$. These coefficients follow from continuity and the Kirchhoff condition; see also \cite{AL}. Thus
\begin{equation}\label{eq:U-basis}
\U\delta_{(a,b)}=-\frac13\delta_{(b,a)}
 +\frac23\sum_{\substack{d\sim b\\d\ne a}}\delta_{(b,d)}.
\end{equation}
Equivalently,
\begin{equation}\label{eq:U-coordinate}
(\U F)(v,w)=\frac23\sum_{a\sim v}F(a,v)-F(w,v).
\end{equation}
The vertex scattering matrix is $\frac23\boldsymbol1\boldsymbol1^*-I_3$, an orthogonal involution. Decomposing the directed edges into incoming and outgoing triples shows that $\U$ is unitary on $\Hh$.

\noindent Free profiles form a strongly continuous unitary group $\mathcal S(s)$ on $\X$:
\begin{equation}\label{eq:transport}
(\mathcal S(s)p)(y)=\U^r p(y-s+r),\qquad
r\in\Z\text{ chosen so that }y-s+r\in I.
\end{equation}
This is transport at unit speed with the above vertex scattering. In particular, $\mathcal S(1)p(y)=\U p(y)$. Unitarity follows by partitioning $I$ according to $r$, and strong continuity follows first for profiles supported away from the endpoints of $I$, then by density. Under $\mathcal J$, this group is the finite-energy evolution of the homogeneous Kirchhoff wave equation.

\noindent An elementary finite-propagation property, used below, is
\begin{equation}\label{eq:finite-speed}
\ip{\delta_{\vec B}}{\U^r\delta_{\vec A}}=0
\quad\text{if }\dist(m(A),m(B))>r,\qquad r\ge0.
\end{equation}

\subsection{Physical scaling}
\begin{lemma}\label{lem:scaling}
\noindent Set $W(s,x)=w(s/c,x)$ and $Q_j(s)=\rho q_j(s/c)$. Then $W$ satisfies \eqref{eq:physical} with $k=\rho=c=1$, controls $Q_j$, and final time $cT$. Moreover,
\begin{equation}\label{eq:scaling}
E_w(T)=\rho^{-1}E_W(cT),\qquad
\norm{Q_j}_{L^2(0,cT)}^2=\rho^2c\norm{q_j}_{L^2(0,T)}^2,
\end{equation}
and, with $\widehat q(\omega)=\int_\R q(t)e^{-i\omega t}\dd t$,
\begin{equation}\label{eq:fourier-scaling}
\widehat Q_j(\xi)=\rho c\,\widehat q_j(c\xi).
\end{equation}
\end{lemma}
\begin{proof}
\noindent The change of variables gives $W_{ss}-W_{xx}=\rho\sum_jq_j(s/c)\delta_{z_j}$. The vertex conditions are unchanged. The energy and Fourier identities follow directly from $s=ct$ and $c^2=k/\rho$.
\end{proof}
\noindent Unless physical units are explicitly displayed, we work from now on with $k=\rho=c=1$.

\section{Reachable states and reconstruction}\label{sec:reach}

\subsection{A profile representation of the control map}
\noindent Recall the actuator vectors defined in \eqref{eq:intro-propagator}:
\begin{equation}\label{eq:actuator}
\xi(z_j)=\frac12(\delta_{\vec A_j}+\delta_{-\vec A_j}),\qquad
\ip{\xi(z_j)}{\xi(z_l)}=\frac12\delta_{jl}.
\end{equation}
Extend the controls by zero outside $(0,T)$. For $y\in I$, define
\[
\mathbb K_T(y)=\{r\in\Z:0<r+y<T\},\qquad n_T(y)=\#\mathbb K_T(y).
\]
Endpoint choices affect only null sets. The contributing integers are nonnegative and consecutive.

\begin{lemma}\label{lem:duhamel}
\noindent For every $q\in L^2(0,T)^M$, there is a unique finite-energy solution from rest, and its terminal profile is
\begin{equation}\label{eq:duhamel}
(\Phi_Tq)(y)=p(T,y)=\sum_{j=1}^M\sum_{r\in\mathbb K_T(y)}
 q_j(T-r-y)\U^r \xi(z_j).
\end{equation}
The map $\Phi_T:L^2(0,T)^M\to\X$ is bounded, with
\begin{equation}\label{eq:rough-bound}
\norm{\Phi_Tq}_{\X}^2\le\frac{M\lceil T\rceil}{2}\norm q_{L^2(0,T)^M}^2.
\end{equation}
\end{lemma}
\begin{proof}
\noindent A source at a midpoint emits the profile $q_j/2$ in each direction, by the one-dimensional d'Alembert formula. A pulse emitted at time $\tau$ has profile coordinate $y$ at time $T$ precisely when $T-\tau=r+y$ for an integer $r\in\mathbb K_T(y)$. Its scattering coefficients are those of $\U^r \xi(z_j)$, which gives \eqref{eq:duhamel} for smooth controls.

\noindent Almost everywhere, $n_T(y)\le\lceil T\rceil$. Cauchy--Schwarz, $\norm{\xi(z_j)}^2=1/2$, and the change of variables $t=T-r-y$ give \eqref{eq:rough-bound}. The same bound at every intermediate time, with the controls restricted to that time interval, allows approximation by smooth controls in the energy norm, uniformly on compact time intervals. The formula also gives continuity of the state in time by continuity of translations in $L^2$ and absolute continuity of the integral on the moving endpoint intervals. The limit solves the equation distributionally and satisfies the vertex conditions in the weak sense. Uniqueness follows from the unitary homogeneous evolution.
\end{proof}

\noindent For $n\ge1$, define the $Mn\times Mn$ Gram matrix
\begin{equation}\label{eq:gram}
\Gr_n=\left(\ip{\U^r \xi(z_j)}{\U^s \xi(z_l)}\right)_{(j,r),(l,s)},
\qquad 1\le j,l\le M,\quad0\le r,s<n.
\end{equation}
It is block Toeplitz since its entries depend on $s-r$. For each $y$, let
\begin{align*}
L_y a&=\sum_{j=1}^M\sum_{r\in\mathbb K_T(y)}a_{j,r}\U^r \xi(z_j),\\
\mathcal K_T(y)&=\Ran L_y
 =\spanop\{\U^r \xi(z_j):1\le j\le M,\ r\in\mathbb K_T(y)\}.
\end{align*}
After reindexing the consecutive integers, $L_y^*L_y=\Gr_{n_T(y)}$.

\begin{theorem}[Closed reachable set and optimal energy bounds]\label{thm:reach}
\noindent Let $T>0$, $N=\lceil T\rceil$, and $\mathcal R_T=\Ran\Phi_T$.
\begin{enumerate}[label=(\roman*),leftmargin=*]
\item The reachable set is the proper closed subspace
\begin{equation}\label{eq:reachable}
\mathcal R_T=\{p\in\X:p(y)\in\mathcal K_T(y)\text{ for almost every }y\in I\}.
\end{equation}
\item The coefficient transformation
\[
(\mathcal W_Tq)(y)=Q_y=(q_j(T-r-y))_{j,r\in\mathbb K_T(y)}
\]
is unitary from $L^2(0,T)^M$ onto the corresponding direct-integral coefficient space. In particular,
\begin{equation}\label{eq:fibre-energy}
\norm{\Phi_Tq}_{\X}^2=\int_I Q_y^*\Gr_{n_T(y)}Q_y\dd y,
\qquad\norm q_2^2=\int_I|Q_y|^2\dd y.
\end{equation}
\item The optimal constants in $c_T\norm q_2^2\le\norm{\Phi_Tq}_{\X}^2\le C_T\norm q_2^2$ are
\begin{equation}\label{eq:optimal-constants}
c_T=\lambda_{\min}(\Gr_N),\qquad C_T=\lambda_{\max}(\Gr_N).
\end{equation}
Both extremes are attained. If $T\le1$, then $\norm{\Phi_Tq}_{\X}^2=\frac12\norm q_2^2$.
\item For one actuator, $c_T>0$ for every $T>0$. Thus $\Phi_T$ is an isomorphism onto $\mathcal R_T$.
\end{enumerate}
\end{theorem}
\begin{proof}
\noindent The change of variables in Lemma~\ref{lem:duhamel} partitions $(0,T)$ into the phase cells indexed by $r$ and proves the unitarity of $\mathcal W_T$. Formula \eqref{eq:fibre-energy} follows from $\Phi_T=L\mathcal W_T$, where $L$ is the fibrewise synthesis operator.

\noindent The set $\mathbb K_T(y)$ takes finitely many values. For a profile satisfying the right-hand side of \eqref{eq:reachable}, set
\begin{equation}\label{eq:pseudoinverse-coefficients}
Q_y=\Gr_{n_T(y)}^{\dagger}L_y^*p(y),
\end{equation}
where $\dagger$ denotes the Moore--Penrose inverse; on a zero-dimensional fibre take $Q_y=0$. These coefficients are measurable and square-integrable, since only finitely many finite-dimensional operators occur. They reconstruct $p$ under $L_y$ and hence define a control through $\mathcal W_T^{-1}$. The field of orthogonal projections $L_y\Gr_{n_T(y)}^{\dagger}L_y^*$ is bounded and measurable, so its range is closed. Each fibre has finite dimension whereas $\Hh$ is infinite-dimensional. Consequently the range is proper and not dense in $\X$.

\noindent Almost everywhere, $n_T(y)\in\{N-1,N\}$, and the set where $n_T(y)=N$ has positive measure. For integer $T$, this equality holds almost everywhere. Interlacing for the principal submatrices $\Gr_{N-1}$ and $\Gr_N$ gives \eqref{eq:optimal-constants}. Taking a coefficient field along an extreme eigenvector on any positive-measure subset where $n_T(y)=N$, and zero elsewhere, proves attainment. When $T\le1$, the nonzero fibres have Gram matrix $\Gr_1=\frac12I_M$.

\noindent For one actuator, suppose $\sum_{r=0}^K a_r\U^r \xi(z_1)=0$ with $a_K\ne0$. If $K=0$, this is impossible. Otherwise choose an outward-oriented edge at midpoint distance $K$ along a ray leaving one endpoint of $A_1$. Earlier iterates do not reach that edge. At time $K$, the unique geodesic contribution is $\frac12(2/3)^K$; the pulse initially travelling in the opposite direction cannot arrive in $K$ steps. Evaluation on this directed edge forces $a_K=0$. Thus every scalar Gram matrix is positive definite.
\end{proof}

\subsection{Minimum-norm controls and observation}
\noindent Let $\mathscr N_T$ be the nonzero values of $n_T(y)$ occurring on sets of positive measure. Define
\begin{equation}\label{eq:gamma}
\gamma_T=\min_{n\in\mathscr N_T}\lambda_{\min}^{+}(\Gr_n)>0,
\end{equation}
where $\lambda_{\min}^{+}$ denotes the smallest strictly positive eigenvalue. For integer $T$, $\mathscr N_T=\{T\}$; otherwise it is $\{\lfloor T\rfloor,\lceil T\rceil\}\setminus\{0\}$. Unlike ordinary extreme eigenvalues, the smallest positive eigenvalues need not obey the same interlacing monotonicity, which is why all occurring fibre sizes are included in \eqref{eq:gamma}.

\begin{corollary}\label{cor:reconstruction}
\noindent Every $p\in\mathcal R_T$ has a unique minimum-norm control $q^\dagger\in(\ker\Phi_T)^\perp$, given by \eqref{eq:pseudoinverse-coefficients} and $q^\dagger=\mathcal W_T^{-1}Q$. Moreover,
\begin{equation}\label{eq:quotient-bound}
\gamma_T\dist(q,\ker\Phi_T)^2
\le\norm{\Phi_Tq}_{\X}^2
\le C_T\dist(q,\ker\Phi_T)^2,
\qquad
\norm{q^\dagger}_2^2\le\gamma_T^{-1}\norm p_{\X}^2.
\end{equation}
For an arbitrary target $p\in\X$, the nearest reachable state is
\begin{equation}\label{eq:projection}
(P_{\mathcal R_T}p)(y)=L_y\Gr_{n_T(y)}^\dagger L_y^*p(y).
\end{equation}
The constant $\gamma_T$ is optimal in the lower quotient bound.
\end{corollary}
\begin{proof}
\noindent Apply the singular-value decomposition to each $L_y$. Its nonzero squared singular values are the positive eigenvalues of $\Gr_{n_T(y)}$. The least-norm coefficients lie in $(\ker L_y)^\perp$, and \eqref{eq:pseudoinverse-coefficients} is exactly their pseudoinverse formula. Integration and the unitarity of $\mathcal W_T$ give all claims. Optimality follows by concentrating on a fibre size and a positive eigenvector attaining \eqref{eq:gamma}.
\end{proof}

\noindent For almost every $t\in(0,T)$, let $r\in\Z$ and $y\in I$ be determined by $T-t=r+y$. Directly from \eqref{eq:duhamel},
\begin{equation}\label{eq:adjoint}
(\Phi_T^*p)_j(t)=\ip{\U^r \xi(z_j)}{p(y)}.
\end{equation}
For smooth backward free waves with terminal profile $p$, this is one half of the time derivative recorded at $z_j$. Formula \eqref{eq:adjoint} defines its $L^2$ extension for arbitrary energy profiles. The same singular-value decomposition gives
\begin{equation}\label{eq:observability}
\gamma_T\norm p_{\X}^2\le\norm{\Phi_T^*p}_{L^2(0,T)^M}^2
\le C_T\norm p_{\X}^2,\qquad p\in\mathcal R_T,
\end{equation}
whereas $\Phi_T^*p=0$ for $p\in\mathcal R_T^\perp$. Thus the natural observation inequality is on the reachable subspace, not on the whole energy space.

\subsection{Regularized synthesis and stability with respect to noise}
\noindent The projection formula \eqref{eq:projection} gives the nearest reachable state, but its numerical implementation can be sensitive when the positive singular values of the synthesis operator are small. In analogy with the best-approximation and cost estimates for point-source controls in \cite{AS3D,AS1D}, we make the regularized inverse explicit. Let $P_T$ denote the orthogonal projection onto $\mathcal R_T$ and use the $\X$ norm defined above.

\begin{theorem}[Tikhonov synthesis and noise stability]\label{thm:tikhonov}
\noindent For $T>0$, $\varepsilon>0$ and $p\in\X$, the functional
\begin{equation}\label{eq:tik-functional}
J_\varepsilon(q;p)=\norm{\Phi_Tq-p}_{\X}^2+\varepsilon\norm q_{L^2(0,T)^M}^2
\end{equation}
has a unique minimizer $q_{\varepsilon,p}$, characterized by
\begin{equation}\label{eq:tik-formula}
q_{\varepsilon,p}=(\Phi_T^*\Phi_T+\varepsilon I)^{-1}\Phi_T^*p.
\end{equation}
In the fibre representation of Theorem~\ref{thm:reach}, it is given by
\begin{equation}\label{eq:tik-fibre}
Q_{\varepsilon,y}=(\Gr_{n_T(y)}+\varepsilon I)^{-1}L_y^*p(y).
\end{equation}
Let $q_p^\dagger$ be the minimum-norm control producing $P_Tp$. Then
\begin{equation}\label{eq:tik-bias}
\norm{q_{\varepsilon,p}-q_p^\dagger}_2
\le\frac{\varepsilon}{\gamma_T+\varepsilon}\norm{q_p^\dagger}_2,
\qquad
\norm{\Phi_Tq_{\varepsilon,p}-P_Tp}_{\X}
\le\frac{\varepsilon}{\gamma_T+\varepsilon}\norm{P_Tp}_{\X}.
\end{equation}
For any $p,\widetilde p\in\X$,
\begin{equation}\label{eq:tik-noise}
\norm{q_{\varepsilon,p}-q_{\varepsilon,\widetilde p}}_2
\le \min\left\{\frac1{2\sqrt\varepsilon},\frac1{\sqrt{\gamma_T}}\right\}
\norm{p-\widetilde p}_{\X}.
\end{equation}
In particular, if $p=\Phi_Tq^\dagger$ is exact and $\norm{p^\delta-p}_{\X}\le\delta$, then
\begin{equation}\label{eq:tik-error}
\norm{q_{\varepsilon,p^\delta}-q^\dagger}_2
\le\frac{\varepsilon}{\gamma_T+\varepsilon}\norm{q^\dagger}_2
+\min\left\{\frac1{2\sqrt\varepsilon},\frac1{\sqrt{\gamma_T}}\right\}\delta.
\end{equation}
\end{theorem}
\begin{proof}
\noindent The functional is strictly convex and coercive for $\varepsilon>0$, and its normal equation gives \eqref{eq:tik-formula}. Conjugating with the unitary coefficient decomposition from Theorem~\ref{thm:reach} gives \eqref{eq:tik-fibre}. Let $\sigma^2$ range over the nonzero eigenvalues of the finite fibre Gram matrices. By \eqref{eq:gamma}, $\sigma^2\ge\gamma_T$. Relative to the pseudoinverse, regularization multiplies the minimum-norm coefficient by $\sigma^2/(\sigma^2+\varepsilon)$. Therefore its relative error is $\varepsilon/(\sigma^2+\varepsilon)$, proving the first bound in \eqref{eq:tik-bias}. On the reachable state, the same diagonal multiplier applies, proving the second bound. On arbitrary data, the regularized inverse has singular values $\sigma/(\sigma^2+\varepsilon)$, bounded both by $1/(2\sqrt\varepsilon)$ and by $1/\sqrt{\gamma_T}$. Integration over the fibres proves \eqref{eq:tik-noise}. The triangle inequality gives \eqref{eq:tik-error}. The zero singular spaces produce no control in either inverse.
\end{proof}
\begin{remark}
\noindent The constants in Theorem~\ref{thm:tikhonov} depend on the fixed horizon through $\gamma_T$. No uniform-in-time coercivity for multiple actuators is asserted. For fixed $T$, the range is already closed; regularization provides a stable filtered inverse and a concrete noise--bias estimate, rather than curing a nonclosed-range problem.
\end{remark}

\section{Uniqueness and dependence for several actuators}\label{sec:multiple}

\noindent Closed range alone does not imply uniqueness of the control. The next two results give a configuration-independent short-time statement and an explicit long-time obstruction.

\begin{proposition}\label{prop:short-time}
\noindent For every finite set of distinct actuator edges, $\Gr_2$ is positive definite. Consequently $\Phi_T$ is injective whenever $0<T\le2$.
\end{proposition}
\begin{proof}
\noindent Let $f$ and $g$ be finite linear combinations of the actuator vectors and assume $f+\U g=0$. Both $f$ and $g$ are symmetric under edge reversal, so $\U g$ is symmetric as well. Put $d(v)=\sum_{w\sim v}g(v,w)$. Formula \eqref{eq:U-coordinate} becomes
\[
(\U g)(v,w)=\frac23d(v)-g(v,w).
\]
Symmetry implies $d(v)=d(w)$ on every edge. Since the tree is connected and $d$ has finite support, $d=0$. A finitely supported symmetric edge field with zero sum at every vertex must vanish: any nonempty finite support is a forest with a leaf, and the sum at that leaf is its single incident nonzero edge value. Hence $g=0$, and then $f=0$. The vectors $\xi(z_j),\U \xi(z_j)$ are therefore linearly independent.
\end{proof}

\noindent Fix a vertex $v_0$. Let $\mathcal A_0$ be its three incident edges and $\mathcal A_1$ the six additional edges incident to its neighbours. All nine edges are distinct. Write
\[
s_0=\sum_{e\in\mathcal A_0}\xi(m(e)),\qquad
s_1=\sum_{e\in\mathcal A_1}\xi(m(e)).
\]

\begin{theorem}[An explicit multi-actuator dependence]\label{thm:dependence}
\noindent The nine-actuator configuration $\mathcal A_0\cup\mathcal A_1$ satisfies
\begin{equation}\label{eq:nine-relation}
(\U^2+I)s_0-\frac23\U(s_0+s_1)=0.
\end{equation}
Its control map is injective for $T\le2$ and has an infinite-dimensional kernel for every $T>2$. Nevertheless its reachable set is closed, and Corollary~\ref{cor:reconstruction} applies at every finite time.
\end{theorem}
\begin{proof}
\noindent Let $J$ reverse directed edges, let $(Kh)(v,w)=h(v)$ for vertex functions $h$, and let $P$ be normalized adjacency,
\[
(Ph)(v)=\frac13\sum_{w\sim v}h(w).
\]
These are bounded operators on their respective $\ell^2$ spaces. From \eqref{eq:U-coordinate},
\[
\U Kh=2KPh-JKh,\qquad \U JKh=Kh.
\]
Thus $(\U^2+I)Kh=2\U KPh$. Put $Bh=(I+J)Kh=(I+\U^{-1})Kh$ and commute the polynomial in $\U$ with $I+\U^{-1}$ to obtain
\begin{equation}\label{eq:vertex-relation}
(\U^2+I)Bh=2\U BPh.
\end{equation}
For $h=\delta_{v_0}$, we have $Bh=2s_0$ and $BPh=\frac23(s_0+s_1)$. Equation \eqref{eq:nine-relation} follows.

\noindent This relation is a nonzero coefficient vector in $\ker\Gr_3$, hence also yields a kernel vector for every $\Gr_N$ with $N\ge3$. For $T>2$, the fibres with $n_T(y)=N=\lceil T\rceil$ occur on a set of positive measure. Multiplying a fixed kernel vector by arbitrary scalar $L^2$ functions on that set gives an infinite-dimensional kernel of $\Phi_T$. Proposition~\ref{prop:short-time} proves injectivity for $T\le2$; the closed-range and reconstruction claims follow from Section~\ref{sec:reach}.
\end{proof}

\noindent The null controls can also be written explicitly. Choose $0<\delta<\min\{1,T-2\}$ and any $h\in L^2(0,\delta)$, extended by zero. Set
\begin{equation}\label{eq:null-controls}
q_e(t)=
\begin{cases}
h(t)-\frac23h(t-1)+h(t-2),&e\in\mathcal A_0,\\
-\frac23h(t-1),&e\in\mathcal A_1.
\end{cases}
\end{equation}
All controls are supported in $(0,T)$. Substitution into \eqref{eq:duhamel}, followed by an integer shift of the summation indices, reduces the terminal profile to \eqref{eq:nine-relation}; therefore $\Phi_Tq=0$. The disjoint supports of the three translates also show that the construction is nontrivial whenever $h\ne0$.

\begin{remark}
\noindent For physical parameters, the configuration-independent injectivity interval is $cT\le2$, and the nine-actuator configuration is noninjective for $cT>2$. The delays in \eqref{eq:null-controls} become $1/c$ and $2/c$. No classification of all injective configurations is asserted here.
\end{remark}

\subsection{Polynomial relations and the first loss of uniqueness}
\noindent We now give a general algebraic description of all possible null controls. Unlike the closed-range theorem, this question depends on the actuator configuration. Let $\mathbb C[z]^M$ denote the space of polynomial vectors $P=(P_1,\ldots,P_M)$, and define
\begin{equation}\label{eq:relation-module}
\mathscr M_{\mathcal A}=\left\{P\in\mathbb C[z]^M:\ \sum_{j=1}^M P_j(\U)\xi(z_j)=0\right\},
\qquad \deg P=\max_j\deg P_j.
\end{equation}
We use $\deg0=-\infty$. Multiplication by $z$ preserves $\mathscr M_{\mathcal A}$ because $\U$ is linear; hence this is a polynomial submodule. Complex coefficients are used for the algebraic statement; the ranks and dimensions agree over the real field because all propagation coefficients are real.

\begin{theorem}[Minimal polynomial relations and exact nullity]\label{thm:module}
\noindent For every fixed finite actuator configuration, either $\mathscr M_{\mathcal A}=\{0\}$, or there exist integers
\[
2\le\nu_1\le\cdots\le\nu_r,\qquad 1\le r\le M,
\]
and polynomial vectors $P^{(1)},\ldots,P^{(r)}\in\mathscr M_{\mathcal A}$, with $\deg P^{(i)}=\nu_i$, such that:
\begin{enumerate}[label=(\roman*),leftmargin=*]
\item Every relation has a unique representation $P=\sum_{i=1}^r a_i(z)P^{(i)}(z)$, where $a_i\in\mathbb C[z]$, and for $P\ne0$,
\begin{equation}\label{eq:predictable-degree}
\deg P=\max_{a_i\ne0}(\deg a_i+\nu_i).
\end{equation}
\item For every $N\ge1$, the nullity of the $MN\times MN$ Gram matrix is exactly
\begin{equation}\label{eq:gram-nullity}
\dim\ker\Gr_N=\sum_{i=1}^r(N-\nu_i)_+,
\qquad (s)_+=\max\{s,0\}.
\end{equation}
In particular, the nullity is eventually affine in $N$, with slope $r$.
\item The terminal control map is injective for every finite time if and only if $\mathscr M_{\mathcal A}=\{0\}$. If this module is nonzero and $\nu_*=\nu_1$, then $\Phi_T$ is injective for $T\le\nu_*$ and has an infinite-dimensional kernel for every $T>\nu_*$. In physical units the threshold is $cT=\nu_*$.
\end{enumerate}
\end{theorem}
\begin{proof}
\noindent Let $P_j(z)=\sum_{s=0}^{N-1}a_{j,s}z^s$. Then $P\in\mathscr M_{\mathcal A}$ if and only if $\sum_{j,s}a_{j,s}\U^s \xi(z_j)=0$. This is equivalent to the coefficient vector belonging to $\ker\Gr_N$, because a Gram matrix is $L^*L$. Thus
\begin{equation}\label{eq:filtered-module}
\ker\Gr_N\simeq\{P\in\mathscr M_{\mathcal A}:\deg P<N\}.
\end{equation}
As a submodule of the free module $\mathbb C[z]^M$ over the principal ideal domain $\mathbb C[z]$, $\mathscr M_{\mathcal A}$ is free of some rank $r\le M$ and possesses a finite polynomial basis. It remains to choose one with the degree property \eqref{eq:predictable-degree}; we give the elementary reduction argument.

\noindent For a nonzero polynomial vector $P$, denote its leading coefficient vector by $\operatorname{lc}P\in\mathbb C^M$. Start with any polynomial basis, and order its members by increasing degree. If their leading coefficient vectors are linearly dependent, choose a dependence and choose among its participating vectors a member $P^{(j)}$ of maximal degree. Replacing this member by
\[
P^{(j)}-\sum_{i\ne j}b_i z^{\deg P^{(j)}-\deg P^{(i)}}P^{(i)}
\]
with suitable constants $b_i$ eliminates its leading coefficient. This is an invertible change of polynomial basis, since the coefficient of $P^{(j)}$ is one, and strictly decreases the sum of the basis degrees. Repeating terminates, since the degrees are nonnegative integers. We obtain a basis whose leading coefficient vectors are linearly independent. In any polynomial combination of its elements, the contributions with maximal value $\deg a_i+\nu_i$ cannot cancel, by that independence. This proves \eqref{eq:predictable-degree}.

\noindent The polynomial combinations of degree below $N$ are therefore exactly those with $\deg a_i<N-\nu_i$ for each $i$. Their dimension is $\sum_i(N-\nu_i)_+$; with \eqref{eq:filtered-module} this proves \eqref{eq:gram-nullity}. Proposition~\ref{prop:short-time} gives $\ker\Gr_2=0$, hence $\nu_i\ge2$. Finally, Theorem~\ref{thm:reach} identifies $\ker\Phi_T$ with the direct integral of the finite Gram kernels. If $T\le\nu_*$, almost every fibre has at most $\nu_*$ integer steps, so every kernel is zero. If $T>\nu_*$, the fibres with $n_T(y)=\lceil T\rceil\ge\nu_*+1$ have positive measure. Fixing one nonzero Gram-kernel vector and multiplying it by arbitrary scalar $L^2$ functions supported on such a fibre set produces infinitely many independent null controls.
\end{proof}

\begin{remark}\label{rem:algebraic-test}
\noindent For a prescribed finite $N$, all the coefficients of $\Gr_N$ can be computed exactly by iterating \eqref{eq:U-basis} on the finite $N$-step neighbourhood of the actuators. Thus $\ker\Gr_N$ gives an exact finite-rank test for uniqueness up to time $T=N$ and determines every polynomial relation of degree below $N$. Theorem~\ref{thm:module} additionally describes the shape of these kernels for all $N$ in terms of the degrees of a reduced module basis. It does \emph{not} claim an a priori universal cutoff which would decide whether the module is zero by finitely many prescribed Gram computations.
\end{remark}

\subsection{Independent local relations on separated clusters}
\noindent The nine-actuator identity is not confined to one distinguished vertex. It is covariant under tree automorphisms, and the proof via the vertex field $Bh$ gives a useful family of local relations.

\begin{corollary}\label{cor:many-relations}
\noindent Let $v_1,\ldots,v_K$ be vertices whose radius-one edge neighbourhoods
\[
\mathcal E(v)=\{e:\ e\text{ meets }v\text{ or meets a neighbour of }v\}
\]
are pairwise edge-disjoint, and assume that every edge in $\bigcup_{i=1}^K\mathcal E(v_i)$ is actuated. Then for every $N\ge1$,
\begin{equation}\label{eq:many-nullity}
\dim\ker\Gr_N\ge K(N-2)_+.
\end{equation}
In particular, the polynomial relation module has rank at least $K$, and for every $T>2$ the control kernel contains $K$ independent families of arbitrary $L^2$ waveforms, each supported on its own nine-edge actuator cluster.
\end{corollary}
\begin{proof}
\noindent Apply \eqref{eq:nine-relation} at each $v_i$ to obtain degree-two polynomial relations $P^{[i]}$. Their coordinate supports are pairwise disjoint by the assumption on the edge neighbourhoods. Thus the $K$ relations are independent even over $\mathbb C[z]$, and so are all their polynomial shifts $z^sP^{[i]}$, $0\le s<N-2$. These $K(N-2)_+$ relations lie in the filtered module in \eqref{eq:filtered-module}, proving \eqref{eq:many-nullity}. Multiplying their coefficient profiles by arbitrary phase-dependent $L^2$ functions yields independent null-control families through the fibre representation, just as in the proof of Theorem~\ref{thm:module}.
\end{proof}

\section{The actuator spectral measure and the energy identity}\label{sec:spectral}

\noindent We now consider one actuator on the edge $A=A_1$, with midpoint $z_1=m(A)$. Let $\mu_{z_1}$ be the spectral measure of $\xi(z_1)$ for $\U$:
\begin{equation}\label{eq:measure-definition}
\ip{\xi(z_1)}{\U^r\xi(z_1)}=\int_{\T}e^{ir\theta}\dd\mu_{z_1}(\theta),
\qquad \mu_{z_1}(\T)=\norm{\xi(z_1)}^2=\frac12.
\end{equation}
The radial propagator and its spectral decomposition are part of the analysis in \cite{AL}. We give the calculation needed for \eqref{eq:measure-definition}, in order to fix all normalizations in the control identity.

\noindent Set
\begin{equation}\label{eq:bands}
\cs=\frac{2\sqrt2}{3},\qquad
\Sig=\{\theta\in\T:|\cos\theta|\le\cs\},\qquad
v(\theta)=\frac{\sqrt{\cs^2-\cos^2\theta}}{|\sin\theta|}\quad(\theta\in\Sig).
\end{equation}
The function $v\boldsymbol1_{\Sig}$ is extended periodically to $\R$.

\noindent The constant $\cs=2\sqrt2/3$ is also the spectral radius of the simple random-walk operator, or normalized adjacency operator, on the degree-three tree \cite{Kesten}. The corresponding spectral structure for homogeneous and regular metric trees is studied in \cite{Carlson,Solomyak}. Here the same branching parameter enters the dispersion relation and the actuator spectral measure.

\subsection{A resolvent calculation}
\begin{proposition}\label{prop:spectral}
\noindent The measure in \eqref{eq:measure-definition} is
\begin{equation}\label{eq:measure}
\dd\mu_{z_1}(\theta)=\frac1{4\pi}v(\theta)\boldsymbol1_{\Sig}(\theta)\dd\theta
 +\frac16\delta_\pi.
\end{equation}
Its absolutely continuous mass is $1/3$. The dispersion relation of the radial walk is
\begin{equation}\label{eq:dispersion}
\cos\theta=\cs\cos\varphi,
\end{equation}
and $v(\theta)=|\dd\theta/\dd\varphi|$. In particular, $0\le v\le\cs$.
\end{proposition}
\begin{proof}
\noindent On either half-tree issuing from $A$, there are $2^n$ edges at level $n\ge1$. Normalize the sums of outward and inward directed edges by $2^{-n/2}$. If $R_n,L_n$ denote the corresponding radial amplitudes on the right half-tree, scattering gives
\begin{equation}\label{eq:radial}
R'_{n+1}=\cs R_n+\tfrac13L_{n+1},\qquad
L'_n=-\tfrac13R_n+\cs L_{n+1},\qquad n\ge0.
\end{equation}
Here $R_0,L_0$ are the amplitudes on the two orientations of $A$. The factor $\cs$ combines transmission $2/3$ with the square-root growth of the number of edges. The reflected coefficient on an inward radial shell is $-1/3+2/3=1/3$, since its sibling has the same amplitude. A Bloch solution of \eqref{eq:radial} gives \eqref{eq:dispersion} and the expression for $v$.

\noindent For $|w|<1$, define
\[
S(w)=\sqrt{(1+w^2)^2-4\cs^2w^2},\quad S(0)=1,
\qquad F(w)=\ip{\xi(z_1)}{(I-w\U)^{-1}\xi(z_1)}.
\]
The branch points of $S$ lie on the unit circle. The decaying radial root is
\[
\zeta(w)=\frac{1+w^2-S(w)}{2\cs w},\qquad \zeta(w)=\cs w+O(w^3).
\]
It satisfies $\cs(\zeta+\zeta^{-1})=w+w^{-1}$ and $|\zeta|<1$ in the disk. Indeed a unit-modulus root would force $w+w^{-1}$ into $[-2\cs,2\cs]$, which is impossible for $|w|<1$.

\noindent The resolvent vector is invariant under interchange of the two half-trees, so $R_0=L_0=a$ and $F(w)=a$. The homogeneous recurrence on the right and the decaying root yield
\[
R_1=\zeta a,\qquad L_1=3(\zeta/w-\cs)a.
\]
At the source, the second equation in \eqref{eq:radial} becomes
\[
a=\frac12+w\bigl(-\tfrac13a+\cs L_1\bigr).
\]
Solving and using $\cs^2+1/9=1$ gives
\begin{equation}\label{eq:generating}
F(w)=\frac14+\frac{S(w)}{4(1-w^2)}-\frac{w}{6(1-w^2)}.
\end{equation}
The identities at $w=0$ are understood by continuity.

\noindent The Carath\'eodory transform of $\mu_{z_1}$ is
\begin{equation}\label{eq:caratheodory}
H(w)=2F(w)-\frac12
 =\frac{S(w)}{2(1-w^2)}-\frac{w}{3(1-w^2)}.
\end{equation}
On the bands, the radial boundary value of the first term has real part $v/2$, while the second term is purely imaginary. On the gaps the real part is zero away from $w=\pm1$. Consequently the absolutely continuous density is $v/(4\pi)$. At $w=1$ the numerator cancels. At $w=-1$, $H(w)\sim[3(1+w)]^{-1}$, which gives an atom of mass $1/6$ at $\pi$. The boundary values are regular on the open bands and gaps apart from that pole, and bounded at the finitely many band endpoints. Thus no other singular component occurs. Since the total mass is $1/2$, the continuous mass is $1/3$.
\end{proof}

\noindent For completeness, the atom has a direct spatial description. Let $\ell(e)=\dist(m(A),m(e))$ and define on both orientations of each edge
\begin{equation}\label{eq:trapped-vector}
v_-(\vec e)=(-1/2)^{\ell(e)}.
\end{equation}
Vertex scattering gives $\U v_-=-v_-$. Moreover,
\[
\norm{v_-}^2=2+\sum_{n\ge1}4\,2^n4^{-n}=6,
\qquad\ip{v_-}{\xi(z_1)}=1.
\]
Thus $P_{\{-1\}}\xi(z_1)=v_-/6$: this projection already has squared norm $1/6$, the full atomic mass in \eqref{eq:measure}. In the continuous wave equation, the corresponding spatial standing waves are proportional, on each edge, to
\[
(-1/2)^{\ell(e)}\cos((2n+1)\pi y),\qquad n\ge0.
\]
They vanish at the vertices and satisfy Kirchhoff matching because each parent coefficient is the negative of the sum of the two child coefficients. Their amplitudes decay sufficiently fast to give finite energy. This localized spectral component and the associated Green-function pole contributions are described in Section~5 of the revised version of \cite{AL}. Related metric-tree eigenfunctions are discussed in \cite{Carlson,Solomyak}.

\subsection{Frequency-domain control energy}
\begin{theorem}[Exact energy identity]\label{thm:energy}
\noindent For $q\in L^2(0,T)$, extended by zero, the final energy is
\begin{equation}\label{eq:energy-identity}
\norm{\Phi_Tq}_{\X}^2
=\frac1{4\pi}\int_{\R}v(\omega)\boldsymbol1_{\Sig}(\omega)
 |\widehat q(\omega)|^2\dd\omega
 +\frac16\sum_{n\in\Z}|\widehat q((2n+1)\pi)|^2.
\end{equation}
In physical units,
\begin{equation}\label{eq:physical-identity}
E_w(T)=\frac Z{4\pi}\int_{\R}
 v(\omega/c)\boldsymbol1_{\Sig}(\omega/c)|\widehat q(\omega)|^2\dd\omega
 +\frac k6\sum_{n\in\Z}|\widehat q((2n+1)\pi c)|^2.
\end{equation}
\end{theorem}
\begin{proof}
\noindent For fixed $\theta\in\T$, form the twisted periodization
\[
F_\theta(s)=\sum_{l\in\Z}q(s+l)e^{-i\theta(s+l)},\qquad s\in[0,1).
\]
It is periodic and belongs to $L^2(0,1)$; at most $\lceil T\rceil$ terms are nonzero almost everywhere. Its Fourier coefficients are $\widehat q(\theta+2\pi n)$, so Parseval gives, for every $\theta$,
\begin{equation}\label{eq:periodized-parseval}
\int_0^1|F_\theta(s)|^2\dd s
=\sum_{n\in\Z}|\widehat q(\theta+2\pi n)|^2
\le\lceil T\rceil\norm q_2^2.
\end{equation}
The scalar spectral representation of \eqref{eq:duhamel} yields
\[
\norm{\Phi_Tq}^2
=\int_{\T}\int_I\left|\sum_r q(T-r-y)e^{ir\theta}\right|^2\dd y\dd\mu_{z_1}(\theta).
\]
After writing $s$ for the fractional part of $T-y$, the inner modulus is $|F_\theta(s)|$. Integrating over an interval of length one, then applying \eqref{eq:periodized-parseval} and \eqref{eq:measure}, proves \eqref{eq:energy-identity}. This argument also justifies the sampled Fourier series for arbitrary $L^2$ controls, without a pointwise Poisson summation assumption. Equations \eqref{eq:scaling}--\eqref{eq:fourier-scaling} give \eqref{eq:physical-identity}.
\end{proof}

\noindent The first term in \eqref{eq:energy-identity} is the energy in the absolutely continuous spectral subspace; the second is the trapped energy. The continuous response vanishes in the gaps, while the atom contributes only at the odd multiples of $\pi$. These statements describe the spectral weighting of a signal, not a perfectly band-limited finite-duration control. Indeed the Fourier transform of a compactly supported $L^2$ function is entire. If its continuous energy vanished, it would vanish on an open band and hence identically. Thus every nonzero finite-duration control has strictly positive continuous energy.

\noindent The frequency-weighted form of \eqref{eq:energy-identity} also connects this calculation to the energy identity for a point source inside a Minnaert bubble \cite{AS-bubbles}. In that setting the Fourier amplitudes are weighted by the bubble's resonant transfer function. Here the continuous weight is determined by the tree's dispersion relation, and the additional atomic term records undamped trapped oscillations. Its coherent accumulation over successive unit-time cells yields the leading gain $N/6$ proved in Section~\ref{sec:cost}.

\begin{corollary}\label{cor:cancel}
\noindent A control excites no trapped energy if and only if
\begin{equation}\label{eq:cancel}
\sum_{l\in\Z}(-1)^l q(s+l)=0\quad\text{for almost every }s\in(0,1).
\end{equation}
Equivalently, $\widehat q((2n+1)\pi)=0$ for every $n\in\Z$. For $T>1$, any control of the form $q(t)=h(t)+h(t-1)$, with $h\in L^2(0,T-1)$ extended by zero, satisfies this condition.
\end{corollary}
\begin{proof}
\noindent Use \eqref{eq:periodized-parseval} at $\theta=\pi$. For the displayed delayed sum, the two alternating periodizations cancel after an index shift.
\end{proof}

\noindent For $T\le1$, the trapped energy is $\norm q_2^2/6$, hence one third of the total energy. For general control times the fraction depends on the signal; it is not fixed by the atomic mass alone.

\begin{remark}
\noindent Let $E_{\U}$ be the projection-valued spectral measure of $\U$ and define the positive matrix measure $\mathsf M$ by $\mathsf M_{jl}(D)=\ip{\xi(z_j)}{E_{\U}(D)\xi(z_l)}$. The same periodization argument gives
\[
\norm{\Phi_Tq}^2=\sum_{n\in\Z}\int_{\T}
 \widehat q(\theta+2\pi n)^*\dd\mathsf M(\theta)
 \widehat q(\theta+2\pi n).
\]
No pointwise positive-definiteness assumption on this matrix measure is required for the closed-range theorem. The dependence in Theorem~\ref{thm:dependence} shows why such an assumption cannot be imposed for every actuator configuration.
\end{remark}

\section{Sharp long-time control costs}\label{sec:cost}

\noindent Throughout this section there is one actuator. Put
\[
a_N=\lambda_{\min}(\Gr_N),\qquad b_N=\lambda_{\max}(\Gr_N),\qquad
\alpha=\arcosh(1/\cs)=\tfrac12\log2.
\]
For $a=(a_0,\ldots,a_{N-1})\in\C^N$, set $P_a(z)=\sum_{r=0}^{N-1}a_rz^r$. The Gram form is
\begin{equation}\label{eq:polynomial-form}
a^*\Gr_Na=\int_{\T}|P_a(e^{i\theta})|^2\dd\mu_{z_1}(\theta),\qquad
|a|^2=\frac1{2\pi}\int_{\T}|P_a(e^{i\theta})|^2\dd\theta.
\end{equation}

\noindent The representation \eqref{eq:polynomial-form} places the control constants in the classical framework of Toeplitz forms \cite{GS}. General exponential lower bounds can be obtained from uncertainty inequalities of Tur\'an--Nazarov type \cite{Nazarov}, applied on a subarc where the continuous density is bounded below. The weighted polynomial estimate used below also identifies the exact exponential rate and the algebraic factor $\sqrt N$ for this actuator measure.

\begin{theorem}[Optimal gain and sharp coercivity scale]\label{thm:sharp}
\noindent There exist constants $A,B>0$, independent of $N$, such that
\begin{equation}\label{eq:sharp-min}
A\sqrt N\,e^{-\alpha N}\le a_N\le B\sqrt N\,e^{-\alpha N},\qquad N\ge1.
\end{equation}
Moreover,
\begin{equation}\label{eq:sharp-max}
\frac N6\le b_N\le\frac N6+\frac{\cs}{2},\qquad
b_N=\frac N6+O(N^{-1})\quad(N\to\infty).
\end{equation}
Consequently, for $N=\lceil T\rceil$,
\[
c_T\asymp\sqrt N\,2^{-N/2},\qquad C_T=\frac N6+O(N^{-1}),
\qquad
\lim_{T\to\infty}-\frac1T\log c_T=\frac12\log2.
\]
The constants implicit in $\asymp$ are uniform in $T$; this notation does not assert a limiting multiplicative prefactor.
\end{theorem}

\subsection{The upper energy bound}
\noindent Write
\begin{equation}\label{eq:rank-one}
\Gr_N=B_N+\frac16ss^*,\qquad s=(1,-1,\ldots,(-1)^{N-1})^{\mathsf t},
\end{equation}
where $B_N$ is the continuous spectral Gram matrix. Since $v\le\cs$, \eqref{eq:polynomial-form} gives $0\le B_N\le(\cs/2)I$. The first two bounds in \eqref{eq:sharp-max} follow immediately.

\noindent To obtain the remainder, put $u=s/\sqrt N$ and $\beta_N=N/6$. The bands are separated from $\pi$, so
\[
\left|\sum_{r=0}^{N-1}(-e^{i\theta})^r\right|
\le\frac2{|1+e^{i\theta}|}\le C\qquad(\theta\in\Sig).
\]
Hence $\ip{u}{B_Nu}=O(N^{-1})$ and $\norm{B_Nu}^2\le(\cs/2)\ip{u}{B_Nu}=O(N^{-1})$. For a unit vector $z=tu+v$ with $v\perp u$, and $N$ large enough that $\beta_N>\cs/2$,
\begin{align*}
z^*\Gr_Nz
&\le\beta_N+\ip{u}{B_Nu}
 +2\norm{B_Nu}\norm v-(\beta_N-\cs/2)\norm v^2\\
&\le\beta_N+\ip{u}{B_Nu}
 +\frac{\norm{B_Nu}^2}{\beta_N-\cs/2}
 =\frac N6+O(N^{-1}).
\end{align*}
This proves \eqref{eq:sharp-max}. The coefficient direction $s$ corresponds to coherent excitation of the trapped mode on successive unit time cells. For real controls, $q(t)=\cos(\pi t)$ on $(0,T)$ also yields the leading gain $T/6+O(1)$ in the energy-to-control-norm ratio, by \eqref{eq:energy-identity}.

\subsection{A weighted polynomial estimate}
\noindent We use Chebyshev polynomials $T_j$ and $U_j$ of the first and second kinds. Their standard identities and orthogonality are recorded, for example, in \cite{Szego}. The estimate needed here is proved below.

\begin{lemma}\label{lem:polynomial}
\noindent Fix $0<d<1$ and $\alpha_d=\arcosh(1/d)$. There exists $C_d>0$ such that, for every polynomial $R$ of degree at most $m$,
\begin{equation}\label{eq:poly-ineq}
\int_{-1}^1\frac{|R(x)|^2}{\sqrt{1-x^2}}\dd x
\le C_d\frac{e^{2m\alpha_d}}{\sqrt{m+1}}
 \int_{-d}^d\sqrt{d^2-x^2}|R(x)|^2\dd x.
\end{equation}
\end{lemma}
\begin{proof}
\noindent Write $R(x)=\sum_{j=0}^m b_jU_j(x/d)$. Orthogonality gives
\begin{equation}\label{eq:U-orthogonality}
\int_{-d}^d\sqrt{d^2-x^2}|R(x)|^2\dd x
=\frac{\pi d^2}{2}\sum_{j=0}^m|b_j|^2.
\end{equation}
We first show
\begin{equation}\label{eq:U-estimate}
\int_{-1}^1\frac{|U_j(x/d)|^2}{\sqrt{1-x^2}}\dd x
\le C_d\frac{e^{2j\alpha_d}}{\sqrt{j+1}}.
\end{equation}
Choose $b=(1+d)/2$ and let $\beta(x)=\arcosh(x/d)$ for $x\ge b$. On $[b,1]$,
\[
U_j(x/d)=\frac{\sinh((j+1)\beta(x))}{\sinh\beta(x)},\qquad
|U_j(x/d)|\le C_de^{j\beta(x)}.
\]
Also $\beta'(x)=(x^2-d^2)^{-1/2}\ge(1-d^2)^{-1/2}$. Thus $\alpha_d-\beta(x)\ge\kappa_d(1-x)$, and integration against $(1-x^2)^{-1/2}$ gives a bound $C_de^{2j\alpha_d}/\sqrt{j+1}$ on this endpoint interval. The same holds at the negative endpoint by parity. On $[-b,b]$, the elementary bound
\[
|U_j(x/d)|\le(j+1)e^{j\arcosh(b/d)}
\]
and $\arcosh(b/d)<\alpha_d$ give the same upper estimate after enlarging the constant. This proves \eqref{eq:U-estimate}.

\noindent Pointwise Cauchy--Schwarz and \eqref{eq:U-estimate} yield
\[
\int_{-1}^1\frac{|R(x)|^2}{\sqrt{1-x^2}}\dd x
\le C_d\Big(\sum_{j=0}^m|b_j|^2\Big)
 \sum_{j=0}^m\frac{e^{2j\alpha_d}}{\sqrt{j+1}}
\le C'_d\frac{e^{2m\alpha_d}}{\sqrt{m+1}}\sum_{j=0}^m|b_j|^2.
\]
The last sum is bounded by its terminal geometric scale, by splitting at $m/2$. Combining with \eqref{eq:U-orthogonality} proves the lemma.
\end{proof}

\subsection{The matching lower coercivity bound}
\noindent Let $P=P_a$ and choose $m=\lceil(N-1)/2\rceil$. The Laurent polynomial $e^{-im\theta}P(e^{i\theta})$ has frequencies between $-m$ and $m$. Its even and odd parts therefore have the form
\begin{equation}\label{eq:AB}
e^{-im\theta}P(e^{i\theta})=A(\cos\theta)+i\sin\theta\,B(\cos\theta),
\qquad \deg A\le m,\quad\deg B\le m-1.
\end{equation}
For $m=0$, take $B=0$. The coefficients of $A,B$ may be complex. Pairing $\theta$ and $-\theta$ cancels their cross terms. With $d=\cs$, this gives the exact identities
\begin{align}
|a|^2&=\frac1\pi\int_{-1}^1
 \frac{|A(x)|^2+(1-x^2)|B(x)|^2}{\sqrt{1-x^2}}\dd x,\label{eq:AB-norm}\\
a^*B_Na&=\frac1{2\pi}\int_{-d}^d\sqrt{d^2-x^2}
 \left(\frac{|A(x)|^2}{1-x^2}+|B(x)|^2\right)\dd x.
\label{eq:AB-energy}
\end{align}
Applying Lemma~\ref{lem:polynomial} to $A$ and $B$, and using $1/(1-x^2)\ge1$ on $[-d,d]$, we obtain
\[
|a|^2\le C\frac{e^{2m\alpha}}{\sqrt{m+1}}\,a^*B_Na
\le C\frac{e^{2m\alpha}}{\sqrt{m+1}}\,a^*\Gr_Na.
\]
Since $2m\le N$ and $m+1\ge N/2$, this proves
\[
a_N\ge A\sqrt N\,e^{-\alpha N}.
\]
Notice that the estimate already holds for the continuous Gram form. The atom is not needed for finite-time scalar coercivity.

\subsection{A matching test polynomial}
\noindent For $N\ge5$, let $m=\lfloor(N-3)/2\rfloor$ and set
\begin{equation}\label{eq:cheb-test}
P_m(z)=(1+z)^2z^mT_m\!\left(\frac{z+z^{-1}}{2d}\right),\qquad d=\cs.
\end{equation}
This is an ordinary polynomial of degree $2m+2<N$. It vanishes at $z=-1$, so its atomic energy is zero. On the bands, $|\cos\theta/d|\le1$, whence $|T_m(\cos\theta/d)|\le1$ and $|P_m(e^{i\theta})|\le4$. Therefore
\begin{equation}\label{eq:test-energy}
\int_{\T}|P_m(e^{i\theta})|^2\dd\mu_{z_1}(\theta)\le16/3.
\end{equation}
For sufficiently small $|\theta|$, put $\beta(\theta)=\arcosh(\cos\theta/d)$. This is smooth near zero and satisfies $\beta(\theta)\ge\alpha-C\theta^2$. Since $T_m(\cosh\beta)=\cosh(m\beta)$, integration on $|\theta|\le\varepsilon/\sqrt m$ gives
\begin{equation}\label{eq:test-norm}
\frac1{2\pi}\int_{\T}|P_m(e^{i\theta})|^2\dd\theta
\ge c\,\frac{e^{2m\alpha}}{\sqrt m}.
\end{equation}
Here $\varepsilon>0$ is fixed so that the interval lies inside the gap around zero; $|1+e^{i\theta}|$ is uniformly bounded below there. Combining \eqref{eq:test-energy}--\eqref{eq:test-norm} in the Rayleigh quotient yields
\[
a_N\le C\sqrt m\,e^{-2m\alpha}\le B\sqrt N\,e^{-\alpha N},
\]
since $N-2m\in\{3,4\}$. Enlarging $B$ covers $1\le N<5$. This completes the proof of Theorem~\ref{thm:sharp}.

\subsection{Interpretation as control costs}
\noindent For one actuator, define the worst minimum squared control norm for unit reachable energy by
\[
\mathfrak C_T=\sup_{\substack{p\in\mathcal R_T\\\norm p_{\X}=1}}
 \norm{\Phi_T^{-1}p}_{L^2(0,T)}^2.
\]
Theorem~\ref{thm:reach} gives $\mathfrak C_T=c_T^{-1}$. Thus
\begin{equation}\label{eq:inverse-cost}
\mathfrak C_T\asymp N^{-1/2}2^{N/2},\qquad
\norm{\Phi_T^{-1}}\asymp N^{-1/4}2^{N/4},\qquad N=\lceil T\rceil.
\end{equation}
These distinguish squared control cost from the norm of the inverse control map.

\noindent In physical units, $N=\lceil cT\rceil$ and the lower and upper energy constants are $Za_N$ and $Zb_N$. In particular,
\[
Za_N\asymp Z\sqrt{\lceil cT\rceil}\,2^{-\lceil cT\rceil/2},\qquad
Zb_N=\frac{kT}{6}+O(Z).
\]
For a fixed reachable target, allowing a longer time cannot increase the minimum control norm, since the same signal can be shifted later and preceded by a period of rest. The growth in \eqref{eq:inverse-cost} concerns the worst target in the time-dependent reachable space, which enlarges with $T$; it is not a claim that every fixed target becomes more expensive.

\section{Further questions}\label{sec:outlook}
\noindent The finite-dimensional phase decomposition separates three questions that need not have the same answer: closedness of the reachable set, uniqueness of the controls, and uniformity of reconstruction estimates as time grows. On the equilateral tree, closedness holds for every finite actuator configuration. Theorem~\ref{thm:module} reduces all-time uniqueness to the vanishing of a polynomial relation module and identifies the precise onset and nullity growth when that module is nonzero. An important open problem is to extract a simple geometric criterion for the vanishing of this module, or an effective configuration-dependent stopping bound for its computation.

\noindent For several actuators, another open problem is to determine the sharp time asymptotics of the smallest positive block-Gram eigenvalue, which governs the worst minimum-norm reconstruction cost. The finite-time estimates in Theorem~\ref{thm:tikhonov} do not resolve this asymptotic question.

\noindent For one actuator, the two-sided estimate in Theorem~\ref{thm:sharp} identifies the exponential and algebraic scales but does not determine a limiting prefactor. Establishing such a prefactor, or possible parity-dependent asymptotics, is a separate spectral problem. Other extensions include nonmidpoint actuator positions, unequal edge lengths, and dissipative vertex conditions. In these settings the common delay structure or the atomic spectral component may change, so the present closed-range and cost arguments do not apply without further analysis.

\noindent A further direction is to introduce resonant vertex or edge interactions. The resulting frequency-dependent scattering would combine the geometric bands of the tree with a resonator transfer function, connecting the Green-function analysis of \cite{AL} with the bubble-control and effective-actuator models in \cite{AS-bubbles,MukherjeeSini}. This extension would require a new analysis of the combined propagation and resonance mechanisms.

\appendix
\section{Reproducible numerical checks}\label{app:numerics}

\noindent The accompanying script \texttt{code/verify\_results.py} reconstructs the displayed figures from the numerical values already reported in Table~\ref{tab:eigenvalues} and the spectral density in \eqref{eq:measure}, and independently checks \eqref{eq:nine-relation} using exact rational arithmetic on a finite neighbourhood containing the two-step light cone. The numerical eigenvalue table is retained from the original revised manuscript. None of the proofs relies on numerical positivity or fitted decay rates.

\subsection{Exact moments and extreme eigenvalues}
\noindent Write
\[
\sqrt{1-\tfrac{14}{9}t+t^2}=\sum_{j\ge0}s_jt^j.
\]
Then $s_0=1$ and
\[
2s_j+\sum_{l=1}^{j-1}s_ls_{j-l}=
\begin{cases}-14/9,&j=1,\\1,&j=2,\\0,&j\ge3.\end{cases}
\]
The generating function \eqref{eq:generating} gives the real moments $c_r=\ip{\xi(z_1)}{\U^r\xi(z_1)}$:
\begin{equation}\label{eq:moment-recurrence}
c_0=\frac12,\qquad c_{2j+1}=-\frac16,\qquad
c_{2j}=\frac14\sum_{l=0}^j s_l\quad(j\ge1).
\end{equation}
Thus $(\Gr_N)_{rs}=c_{|r-s|}$, without any spatial truncation of the tree. Table~\ref{tab:eigenvalues} reports rounded values from the supplied computation. Its last column is bounded on the tested range, consistently with \eqref{eq:sharp-min}; it is not used to assert convergence to a prefactor.

\begin{table}[htbp]
\centering
\caption{Extreme scalar Gram eigenvalues and the sharp coercivity scale.}\label{tab:eigenvalues}
\begin{tabular}{@{}rrrr@{}}
\toprule
$N$ & $a_N$ & $b_N$ & $a_N/(\sqrt N\,2^{-N/2})$\\
\midrule
1  & $5.0000000\times10^{-1}$ & $0.50000000$ & $0.707107$\\
2  & $3.3333333\times10^{-1}$ & $0.66666667$ & $0.471405$\\
4  & $2.2222222\times10^{-1}$ & $0.88888889$ & $0.444444$\\
8  & $8.7791495\times10^{-2}$ & $1.42855888$ & $0.496624$\\
15 & $1.3475827\times10^{-2}$ & $2.54354985$ & $0.629847$\\
30 & $1.1212961\times10^{-4}$ & $5.02196605$ & $0.670826$\\
60 & $5.0439561\times10^{-9}$ & $10.01149968$ & $0.699191$\\
80 & $5.7396165\times10^{-12}$ & $13.34183050$ & $0.705566$\\
\bottomrule
\end{tabular}
\end{table}

\subsection{The nine-actuator relation}
\noindent The script constructs the degree-three tree through depth four from $v_0$. This contains the entire two-step light cone of the nine source edges; no propagated amplitude reaches an artificial boundary at a scattering step. Starting from $s_0$ and $s_0+s_1$, it evaluates
\[
\U^2s_0+s_0-\frac23\U(s_0+s_1)
\]
using rational coefficients throughout. Every coefficient is exactly zero. This provides an independent computational check of the algebraic identity in Theorem~\ref{thm:dependence}, rather than an inference from a small floating-point eigenvalue.

\clearpage
\begin{figure}[H]
\centering
\includegraphics[width=0.89\textwidth]{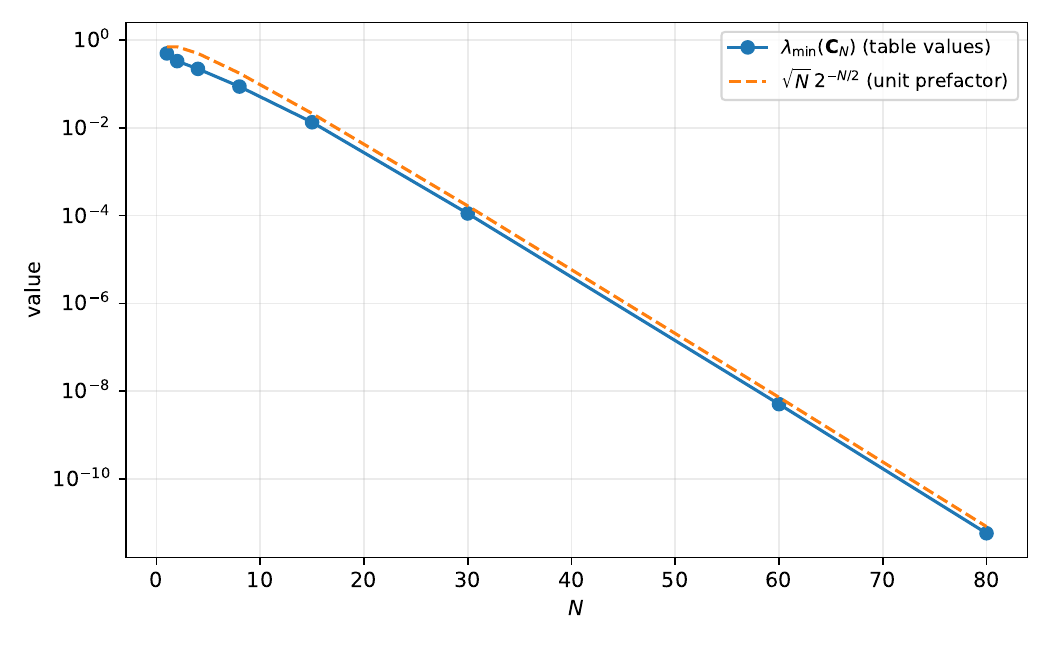}
\caption{Computed smallest Gram eigenvalues and the theoretical scale $\sqrt N\,2^{-N/2}$. The comparison curve has unit prefactor and is not a fitted asymptotic equivalent.}\label{fig:coercivity}
\end{figure}

\begin{figure}[H]
\centering
\includegraphics[width=0.89\textwidth]{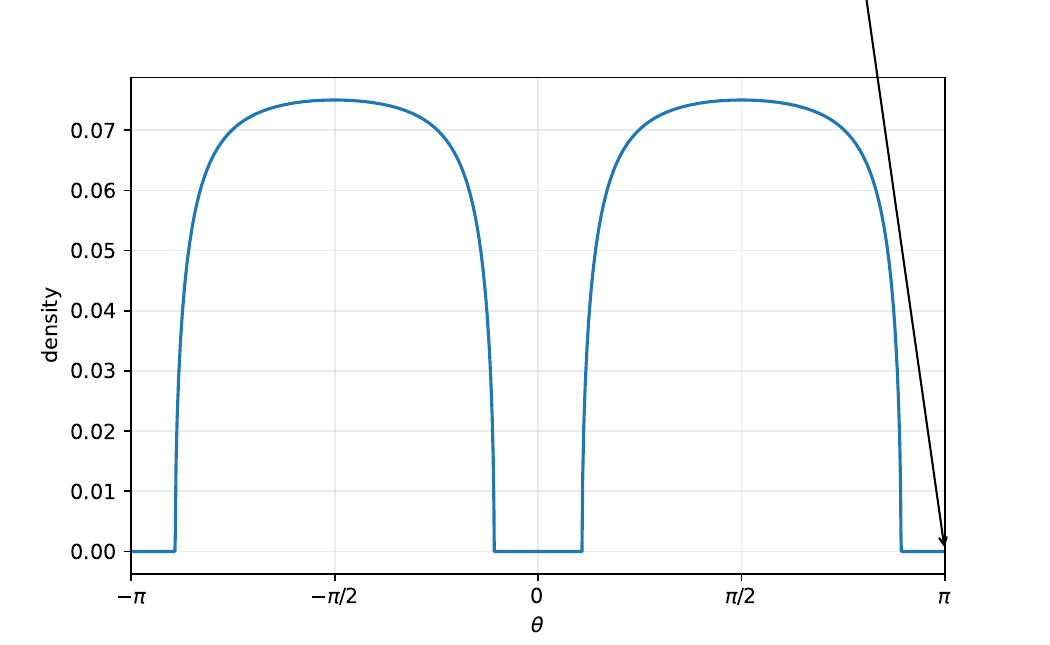}
\caption{The continuous density $v\boldsymbol1_{\Sig}/(4\pi)$ of the actuator measure on one period. The annotation at $\pi$ indicates an atom of mass $1/6$; its arrow height is not a density value.}\label{fig:measure}
\end{figure}


\noindent\textbf{AI Declaration}\par

\noindent AI tools were used to assist with language editing, mathematical review, and the optimization of selected proofs. The authors are responsible for all mathematical results, references, and the final version of the manuscript.

\end{document}